\documentclass[11pt,reqno]{amsart}
\usepackage{amsmath,amsthm,amssymb,natbib,geometry,bm,indentfirst,lineno,setspace,fullpage,enumitem,mathrsfs}
\usepackage[colorlinks,linkcolor=blue]{hyperref}
\usepackage[T1]{fontenc}
\numberwithin{equation}{section}
\setlist{itemsep=0.25em, topsep=0.4em}

\title{Directed 4-Cycle Decompositions of Eulerian Bipartite Tournaments}
\author{Danni Li}
\address{School of Mathematics and Statistics, Beijing Institute of Technology, China}
\email{lidanni\_dany@163.com}
\author{Bin Wang}
\address{School of Mathematics and Statistics, Beijing Institute of Technology, China}
\email{bin.wang@bit.edu.cn}

\begin{document}
\date{}
\newtheorem{thm}{Theorem}[section]
\newtheorem{dfn}[thm]{Definition}
\newtheorem{lem}[thm]{Lemma}
\newtheorem{prop}[thm]{Proposition}
\newtheorem{coro}[thm]{Corollary}
\newtheorem{emp}[thm]{Example}
\newtheorem{rmk}[thm]{Remark}
\newtheorem{conj}[thm]{Conjecture}
\newtheorem{fact}[thm]{Fact}
\newtheorem{claim}{Claim}[section]

\onehalfspacing
\begin{abstract}
    Brualdi and Shen [\emph{J. Combin. Theory Ser. B}, 2002] conjectured that every Eulerian bipartite tournament admits a decomposition into directed $4$-cycles.
    We establish this conjecture asymptotically by showing that every Eulerian orientation of $K_{m,n}$ contains a collection of pairwise arc-disjoint directed $4$-cycles covering all but $o(mn)$ arcs when $\min\{m,n\}$ is sufficiently large.
    As a consequence, we show that for sufficiently large $n$, every Eulerian tournament on $n$ vertices admits a packing of directed $4$-cycles covering all but $o(n^2)$ arcs.
    Moreover, we establish the conjecture exactly for bipartite tournaments with small parts or highly unbalanced parts, namely, for Eulerian orientations of $K_{m,n}$ with $m\le 6$ or $n\ge 2m^7$.
\end{abstract}
\maketitle
\section{Introduction}
\subsection{Brualdi--Shen Conjecture.}
A \emph{digraph} $D$ consists of a vertex set $V(D)$ and an arc set $E(D)$, where each arc is an ordered pair of distinct vertices.
Suppose $u,v\in V(D)$.
We write $uv$ for an arc directed from $u$ to $v$.
Throughout this paper, all graphs and digraphs are assumed to be finite and contain no loops, parallel edges, or antiparallel arcs unless otherwise stated.
An \emph{orientation} of a graph $G$ is a digraph obtained from $G$ by assigning a direction to each edge of $G$.
A \emph{tournament} is an orientation of a complete graph, and a \emph{bipartite tournament} is an orientation of a complete bipartite graph.
A digraph is called \emph{Eulerian} if the in-degree and out-degree of every vertex are equal.
An \emph{Eulerian bipartite tournament} is thus an orientation of a complete bipartite graph in which every vertex has equal in-degree and out-degree.
A \emph{directed $4$-cycle}, denoted by $\overrightarrow{C}_4$, is a digraph on four distinct vertices $v_1,v_2,v_3,v_4$ with arc set $\{v_1v_2,v_2v_3,v_3v_4,v_4v_1\}$.
Throughout this paper, we simply write $C_4$ for $\overrightarrow{C}_4$.
A \emph{$C_4$-packing} in a digraph $D$ is a collection of pairwise arc-disjoint copies of $C_4$ in $D$.
A $C_4$-packing is called a \emph{$C_4$-decomposition} of $D$ if its members collectively cover every arc of $D$.

A well-known conjecture due to Brualdi and Shen \cite{BrualdiShen2002} states that every Eulerian bipartite tournament admits a $C_4$-decomposition.
The conjecture arose from the study of distances in interchange graphs; see \cite{Brualdi1980, Ryser1957} for more details.
Let $K_{m,n}$ denote the complete bipartite graph with vertex classes of sizes $m$ and $n$.
Note that an Eulerian orientation of $K_{m,n}$ exists only if both $m$ and $n$ are even, since every vertex in an Eulerian digraph has equal in-degree and out-degree.
Thus we always assume that $m$ and $n$ are positive even integers when discussing this problem.
The results of Brualdi and Shen \cite{BrualdiShen2002} and Shen and Yuster \cite{ShenYuster2002} imply that every Eulerian orientation of $K_{m,n}$ admits a $C_4$-packing of size at least $\frac{5-\sqrt{17}}{16}mn$ and $\frac{mn}{12}$, respectively.
Yuster \cite{Yuster2005} subsequently improved this lower bound to $(1-o(1))\frac{mn}{4+\sqrt{8}}$, where $o(1)\to 0$ as $\min\{m,n\}\to\infty$.
Yuster \cite{Yuster2005} also studied $C_4$-packings in Eulerian tournaments.
By combining his result on Eulerian bipartite tournaments with a probabilistic argument, he showed that every Eulerian tournament on $n$ vertices admits a $C_4$-packing of size at least $(1-o(1))\frac{n^2}{8+\sqrt{32}}$.
In 2015, Del Valle Vega \cite{DelValleVega2015} reported a proof of the conjecture in the balanced case $m=n$.
We also note that two related AI-assisted works \cite{Eriksson2026, wispiANt2026} appeared on December 9, 2026.
The former studies exact $C_4$-decompositions of Eulerian bipartite tournaments with small parts and fractional $C_4$-packings in consecutive circulant tournaments, while the latter establishes asymptotic $C_4$-decompositions of Eulerian bipartite tournaments and Eulerian tournaments via fractional packings.
Our work was initiated prior to the public release of these two works and has been developed independently.
More precisely, our proof in the asymptotic case uses a different approach, while our result in the exact case covers a significantly broader range of parameters.

\subsection{Our Results.}
In this paper, we establish the asymptotic version of the Brualdi--Shen conjecture as follows.
\begin{thm}\label{thm:main}
    For every $0<\varepsilon<1$, there exists a positive integer $n_0$ such that for all even integers $m,n\geq n_0$, every Eulerian orientation of $K_{m,n}$ admits a $C_4$-packing of size at least $(1-\varepsilon)\frac{mn}{4}$.
\end{thm}

As a consequence of Theorem~\ref{thm:main}, we establish an analogous result for Eulerian tournaments.
Note that every Eulerian tournament has an odd number of vertices.
\begin{thm}\label{thm:coro}
    For every $0<\varepsilon<1$, there exists a positive integer $n_0$ such that for all odd integers $n\ge n_0$, every Eulerian tournament on $n$ vertices admits a $C_4$-packing of size at least $(1-\varepsilon)\frac{n^2}{8}$.
\end{thm}
Since a $C_4$-packing in an Eulerian orientation of $K_{m,n}$ has size at most $\frac{mn}{4}$ and a $C_4$-packing in an Eulerian tournament on $n$ vertices has size at most $\frac{n(n-1)}{8}$, Theorem \ref{thm:main} and Theorem \ref{thm:coro} are asymptotically optimal.

Moreover, we resolve the Brualdi--Shen conjecture exactly in the small part case or in the highly unbalanced case as follows.
\begin{thm}\label{thm:main2}
    For all positive even integers $m,n$ with {\(m\le 6\)} or $n\ge 2m^7$, every Eulerian orientation of $K_{m,n}$ admits a $C_4$-decomposition.
\end{thm}
Our proof of Theorem~\ref{thm:main} is based on the study of matchings in an auxiliary $4$-graph, whose vertices correspond to the arcs of the given Eulerian bipartite tournament.
Rather than including all copies of $C_4$ as edges of the auxiliary hypergraph, we select a suitable collection of them by constructing regular bipartite graphs associated with pairs of vertices in one vertex class.
This construction ensures that the average degree of the auxiliary hypergraph is asymptotically equal to its maximum degree, while its maximum 2-degree is negligible compared with its maximum degree.
Applying Kahn's theorem on hypergraph edge coloring then yields an almost perfect matching in the auxiliary hypergraph and hence the desired $C_4$-packing.
To prove Theorem~\ref{thm:coro}, we randomly partition the vertex set of an Eulerian tournament into sets of equal even size and a small remaining set.
By reversing a small proportion of the arcs, we can make all the bipartite tournaments between distinct sets of equal size Eulerian.
Applying Theorem~\ref{thm:main} to these bipartite tournaments and discarding the copies of $C_4$ containing reversed arcs yields the desired $C_4$-packing.
To prove Theorem~\ref{thm:main2}, in the small part case, we exploit the structural properties of Eulerian bipartite tournaments.
In the highly unbalanced case, we partition the arcs into directed paths of length two and use linear programming and local switches to ensure that these paths can be paired with their oppositely directed counterparts to form a $C_4$-decomposition.

The rest of this paper is organized as follows.
In Section 2, we introduce the necessary notation and recall Kahn's theorem on hypergraph edge coloring.
In Section 3, we establish asymptotic $C_4$-decompositions of Eulerian bipartite tournaments and Eulerian tournaments.
In Section 4, we establish exact $C_4$-decompositions of Eulerian bipartite tournaments in the small part and highly unbalanced cases.
We conclude in Section 5 with a discussion of open problems.

\section{Notation and Preliminaries}

For a positive integer $n$, let $[n]:=\{1,\dots,n\}$.
For a digraph $D$ and a vertex $v\in V(D)$, the \emph{out-neighborhood} and \emph{in-neighborhood} of $v$ are defined as $N_D^+(v):=\{u\in V(D):vu\in E(D)\}$ and $N_D^-(v):=\{u\in V(D):uv\in E(D)\},$ respectively.
The \emph{out-degree} and \emph{in-degree} of $v$ are defined as $d_D^+(v):=|N_D^+(v)|$ and $d_D^-(v):=|N_D^-(v)|$, respectively.
For a subset $S\subseteq V(D)$, let $D[S]$ denote the induced subdigraph of $D$ with vertex set $S$ and arc set $\{uv\in E(D):u,v\in S\}$.

A \emph{hypergraph} $\mathcal H$ consists of a vertex set $V(\mathcal H)$ and an edge set $E(\mathcal H)$, where each edge is a nonempty subset of $V(\mathcal H)$.
A hypergraph is called \emph{$r$-uniform}, or an \emph{$r$-graph} for short, if every edge has size $r$.
For a vertex $v\in V(\mathcal H)$, the \emph{degree} $d_{\mathcal H}(v)$ is the number of edges of $\mathcal H$ containing $v$.
For two distinct vertices $u,v\in V(\mathcal H)$, the \emph{2-degree} $d_{\mathcal H}(u,v)$ is the number of edges of $\mathcal H$ containing both $u$ and $v$.
We denote by $\Delta(\mathcal H)$ and $\Delta_2(\mathcal H)$ the maximum degree and maximum 2-degree of $\mathcal H$, respectively.
A \emph{proper edge coloring} of $\mathcal H$ is an assignment of colors to its edges such that any two intersecting edges receive distinct colors.
The \emph{edge chromatic number} $\chi(\mathcal H)$ is the minimum number of colors required for a proper edge coloring of $\mathcal H$.
A \emph{matching} in $\mathcal H$ is a collection of pairwise disjoint edges of $\mathcal H$.
The \emph{matching number} $\nu(\mathcal H)$ is the maximum size of a matching in $\mathcal H$.
Since each color class in a proper edge coloring of $\mathcal H$ is a matching, we have $|E(\mathcal H)|\leq\nu(\mathcal H)\chi(\mathcal H)$.

We will use the following lemma due to Kahn \cite{Kahn1996} on the edge chromatic number of hypergraphs.
\begin{lem}[Kahn {\cite{Kahn1996}}]\label{thm:kahn}
    For every $\varepsilon>0$ and every positive integer $r$, there exist $d_0>0$ and $D_0>0$ such that the following holds.
    Let $\mathcal H$ be an $r$-graph with $\Delta(\mathcal H)\geq D_0$ and $\Delta_2(\mathcal H)\leq d_0\Delta(\mathcal H)$.
    Then $\chi(\mathcal H)\leq(1+\varepsilon)\Delta(\mathcal H).$
\end{lem}
\section{Asymptotic $C_4$-decompositions}
\subsection{Eulerian bipartite tournaments}
\begin{proof}[Proof of Theorem \ref{thm:main}]
    Suppose $0<\varepsilon<1$.
    Let $D$ be an Eulerian orientation of $K_{m,n}$ with vertex classes $U=\{u_1,\dots,u_m\}$ and $V=\{v_1,\dots,v_n\}$.
    Set $s:=\lfloor\sqrt{n}\rfloor$.
    For each pair $i,j\in [m]$ with $i<j$, let $A_{ij}:=N_D^+(u_i)\cap N_D^-(u_j)$ and $B_{ij}:=N_D^-(u_i)\cap N_D^+(u_j).$
    Since $D$ is an Eulerian orientation of $K_{m,n}$, we have $N_D^-(u)=V\setminus N_D^+(u)$ and $d_D^+(u)=\frac{n}{2}$ for every $u\in U$.
    It follows that $|A_{ij}|-|B_{ij}|=|N_D^+(u_i)\setminus N_D^+(u_j)| -|N_D^+(u_j)\setminus N_D^+(u_i)|=d_D^+(u_i)-d_D^+(u_j)=0$.
    Let $r_{ij}:=|A_{ij}|=|B_{ij}|$.
    By double counting the directed paths of length two with both endpoints in $U$, we obtain $2\sum_{1\leq i<j\leq m}r_{ij}=\sum_{v\in V}d_D^-(v)d_D^+(v)=m^2n/4$, which implies that
    \begin{align}\label{inq:sum_r}
        \sum_{1\leq i<j\leq m}r_{ij}=\frac{m^2n}{8}.
    \end{align}

    For each pair $i,j\in [m]$ with $i<j$, let $K_{A_{ij},B_{ij}}$ denote the complete bipartite graph with vertex classes $A_{ij}$ and $B_{ij}$.
    If $r_{ij}=0$, let $G_{ij}$ be the empty graph.
    Otherwise, write $A_{ij}=\{a_1,\dots,a_{r_{ij}}\}$ and $B_{ij}=\{b_1,\dots,b_{r_{ij}}\}$.
    For each $\ell\in [r_{ij}]$, let $M_\ell:=\left\{a_p b_{1+((p+\ell-2)\bmod r_{ij})}: p\in[r_{ij}]\right\}.$
    Clearly, these $r_{ij}$ perfect matchings are pairwise edge-disjoint and partition the edge set of $K_{A_{ij},B_{ij}}$.
    Let $G_{ij}$ be the spanning subgraph of $K_{A_{ij},B_{ij}}$ obtained by taking the union of any $\min\{s,r_{ij}\}$ of these perfect matchings.
    By construction, $G_{ij}$ is $\min\{s,r_{ij}\}$-regular and $|E(G_{ij})|=r_{ij}\min\{s,r_{ij}\}.$

    Define a $4$-graph $\mathcal H$ with vertex set $V(\mathcal H):=E(D)$ and edge set $E(\mathcal H):=\bigl\{ \{u_i a,au_j,u_j b,bu_i\}:\allowbreak 1\leq i<j\leq m,\, a\in A_{ij},\,b\in B_{ij},\, ab\in E(G_{ij}) \bigr\}$.
    Note that every matching in $\mathcal H$ corresponds to a $C_4$-packing in $D$.
    We now estimate the maximum degree and maximum 2-degree of $\mathcal H$.
    Fix an arc $e\in E(D)$ with endpoints $u_i\in U$ and $v_k\in V$, where $i\in [m]$ and $k\in [n]$.
    If $e=u_iv_k$, then choose $u_j\in N_D^+(v_k)$, where $j\in[m]$; otherwise, choose $u_j\in N_D^-(v_k),$ where $j\in[m]$.
    In either case, there are $\frac{m}{2}$ such choices.
    Then every edge of $\mathcal H$ in which the endpoints of its arcs include $u_i,v_k,u_j$ must also have a neighbor of $v_k$ in $G_{\min\{i,j\},\max\{i,j\}}$ among the endpoints of its arcs.
    There are at most $s$ such choices.
    Therefore,
    \begin{align}\label{eq:maximum-degree}
        \Delta(\mathcal H)\leq\frac{ms}{2}.
    \end{align}
    Fix two distinct arcs $e,f\in E(D)$.
    If $e$ and $f$ have a common vertex in $U$, then there are at most $\frac{m}{2}$ choices of the other vertex in $U$ of a copy of $C_4$ containing both $e$ and $f$.
    Thus, $d_{\mathcal H}(e,f)\leq \frac{m}{2}$.
    If $e$ and $f$ have a common vertex $v\in V$, let $u_i$ and $u_j$ be their other endpoints in $U$, where $i,j\in [m]$ with $i<j$.
    Then every edge of $\mathcal H$ containing both $e$ and $f$ has a neighbor of $v$ in $G_{ij}$ among the endpoints of its arcs.
    There are at most $s$ such choices.
    Thus, $d_{\mathcal H}(e,f)\leq s$.
    If $e$ and $f$ have no common vertex, then all four vertices of a copy of $C_4$ containing both $e$ and $f$ are determined, and hence $d_{\mathcal H}(e,f)\leq 1$.
    Consequently,
    \begin{align}\label{eq:maximum-codegree}
        \Delta_2(\mathcal H) \leq\max\left\{\frac{m}{2},s\right\}.
    \end{align}
    We next estimate the number of edges of $\mathcal H$.
    By the construction of $\mathcal H$ and equation \eqref{inq:sum_r}, we have $|E(\mathcal H)|=\sum_{1\leq i<j\leq m} r_{ij}\min\{s,r_{ij}\}=s\sum_{1\leq i<j\leq m}r_{ij} -\sum_{\substack{1\leq i<j\leq m, r_{ij}<s}} r_{ij}(s-r_{ij})\geq\frac{m^2ns}{8} -\binom{m}{2}\frac{s^2}{4}\geq\left(1-\frac{s}{n}\right) \frac{m^2ns}{8}$, where the first inequality follows from $r_{ij}(s-r_{ij})\leq s^2/4$.
    Since $\mathcal H$ is $4$-uniform and $|V(\mathcal H)|=mn$, we have
    \begin{align}\label{inq:degree_lower}
        \Delta(\mathcal H) \geq\frac{4|E(\mathcal H)|}{|V(\mathcal H)|} \geq\left(1-\frac{s}{n}\right)\frac{ms}{2}.
    \end{align}
    Moreover, by inequalities \eqref{eq:maximum-codegree} and \eqref{inq:degree_lower}, we have
    \begin{align}\label{inq:quotient}
        \frac{\Delta_2(\mathcal H)}{\Delta(\mathcal H)} \le \left(1+\frac{s}{n-s}\right)\left(\frac{1}{s}+\frac{2}{m}\right).
    \end{align}

    Let $\varepsilon'=\frac{\varepsilon}{2(1-\varepsilon)}$, and let $d_0$ and $D_0$ be the constants given by Lemma~\ref{thm:kahn} with $r=4$ and $\varepsilon=\varepsilon'$.
    Choose a positive integer $n_0$ such that $\frac{ms}{4}\ge D_0$, $\frac{2}{s}+\frac{4}{m}\le d_0$ and $\frac{s}{n}\leq\frac{\varepsilon}{2}$ for all even integers $m,n\ge n_0$.
    This can be done since $s=\lfloor\sqrt{n}\rfloor$.
    By inequalities \eqref{eq:maximum-degree}, \eqref{inq:degree_lower}, \eqref{inq:quotient}, and Lemma~\ref{thm:kahn}, we have $\chi(\mathcal H) \leq(1+\varepsilon')\Delta(\mathcal H)\le(1+\varepsilon')\frac{ms}{2}$.
    Consequently,
    \[\nu(\mathcal H)\ge \frac{|E(\mathcal H)|}{\chi(\mathcal H)} \geq \frac{\left(1-\frac{s}{n}\right)\frac{m^2ns}{8}}{(1+\varepsilon')\frac{ms}{2}} \ge (1-\varepsilon)\frac{mn}{4}.\]
    Thus, there exists a $C_4$-packing of $D$ with size at least $(1-\varepsilon)\frac{mn}{4}$.
\end{proof}
We remark that the motivation for the construction of $\mathcal H$ comes from the following observation.
Let $\mathcal H$ be a nonempty $r$-graph for some fixed $r\geq 2$, with average degree $\bar d(\mathcal H)$.
If $\Delta_2(\mathcal H)=o(\Delta(\mathcal H))$, then by Kahn's theorem, $\chi(\mathcal H)\leq(1+o(1))\Delta(\mathcal H)$.
Consequently, $\nu(\mathcal H) \geq\frac{|E(\mathcal H)|}{\chi(\mathcal H)}\geq\frac{|V(\mathcal H)|\bar d(\mathcal H)} {r(1+o(1))\Delta(\mathcal H)}.$
Thus, if additionally $\bar d(\mathcal H)=(1-o(1))\Delta(\mathcal H)$, then $\nu(\mathcal H)\geq (1-o(1))\frac{|V(\mathcal H)|}{r}.$
In our setting, the vertices of $\mathcal H$ represent the arcs to be decomposed, and its uniformity $r$ is the length of the cycles in the decomposition.
Thus, $\frac{|V(\mathcal H)|}{r}$ is precisely the number of cycles required for an exact decomposition.

\subsection{Eulerian tournaments}
\begin{proof}[Proof of Theorem \ref{thm:coro}]
    Fix $0<\varepsilon<1$, and let $T$ be an Eulerian tournament on $n$ vertices.
    Set $s:=2\left\lfloor\sqrt n\right\rfloor$ and $r:=\left\lfloor \frac{n}{s}\right\rfloor$.
    Choose a uniformly random partition of $V(T)$ into sets $V_1,\ldots,V_r$ of size $s$ and a remaining set of size less than $s$.
    For every $i,j\in [r]$ with $i<j$, let $T_{ij}$ be the random bipartite tournament consisting of the arcs of $T$ between $V_i$ and $V_j$.

    Fix $i,j\in[r]$ with $i<j$.
    We make $T_{ij}$ Eulerian in two steps.
    First, for each $u\in V_i$, reverse $\left|d^+_{T_{ij}}(u)-\frac{s}{2}\right|$ arcs incident with $u$ so that its out-degree becomes $\frac{s}{2}$.
    Denote the resulting bipartite tournament by $T_{ij}^*$.
    Then $d^+_{T_{ij}^*}(u)=\frac{s}{2}$ for every $u\in V_i$, and
    \begin{align}\label{inq:first-reverse}
        \sum_{v\in V_j} \left|d^+_{T_{ij}^*}(v)-\frac{s}{2}\right| \le \sum_{u\in V_i} \left|d^+_{T_{ij}}(u)-\frac{s}{2}\right| +\sum_{v\in V_j} \left|d^+_{T_{ij}}(v)-\frac{s}{2}\right|.
    \end{align}
    Second, we adjust the out-degrees of the vertices in $V_j$ while preserving those in $V_i$.
    Since $\sum_{v\in V_j}d^+_{T_{ij}^*}(v)=s^2-\sum_{u\in V_i}d^+_{T_{ij}^*}(u)=\frac{s^2}{2},$ if there exists $v\in V_j$ with $d^+_{T_{ij}^*}(v)>\frac{s}{2}$, then there exists $v'\in V_j$ with $d^+_{T_{ij}^*}(v')<\frac{s}{2}$.
    Since $d^-_{T_{ij}^*}(v')\ge \frac{s}{2}$, we have $N^+_{T_{ij}^*}(v)\cap N^-_{T_{ij}^*}(v')\ne\emptyset.$
    Choose a vertex $u$ in this intersection and reverse the arcs $vu$ and $uv'$.
    This preserves the out-degree of every vertex in $V_i$ and decreases the total absolute deviation of the out-degrees of the vertices in $V_j$ from $\frac{s}{2}$ by two.
    Repeating this procedure until every vertex in $V_j$ has out-degree $\frac{s}{2}$, we obtain an Eulerian bipartite tournament $T_{ij}'$.
    By inequality \eqref{inq:first-reverse}, in total, we reverse at most $2\sum_{u\in V_i} \left|d^+_{T_{ij}}(u)-\frac{s}{2}\right| +\sum_{v\in V_j} \left|d^+_{T_{ij}}(v)-\frac{s}{2}\right|$ arcs.

    Fix $i,j\in[r]$ with $i<j$.
    By Theorem~\ref{thm:main} with $\left(\frac{\varepsilon}{2},s,s\right)$ playing the roles of $\left(\varepsilon,m,n\right)$, each $T'_{ij}$ admits a $C_4$-packing of size at least $\left(1-\frac{\varepsilon}{2}\right)\frac{s^2}{4}$ for sufficiently large $s$.
    Discarding every cycle containing a reversed arc gives a $C_4$-packing of $T_{ij}$ of size at least $\left(1-\frac{\varepsilon}{2}\right)\frac{s^2}{4}- 2\sum_{u\in V_i} \left|d^+_{T_{ij}}(u)-\frac{s}{2}\right| -\sum_{v\in V_j} \left|d^+_{T_{ij}}(v)-\frac{s}{2}\right|$.
    Since the $T_{ij}$ are pairwise arc-disjoint, combining these packings yields a $C_4$-packing of $T$ of size at least $\left(1-\frac{\varepsilon}{2}\right) \binom r2\frac{s^2}{4} -2\sum_{\substack{i,j\in[r]\\i\ne j}}\sum_{u\in V_i} \left|d_{T_{\min\{i,j\},\max\{i,j\}}}^+(u)-\frac{s}{2}\right|.$

    Fix distinct $i,j\in[r]$ and suppose that $u\in V_i$.
    Let $X_\ell$ be the indicator random variable that the $\ell$-th vertex selected for $V_j$ is an out-neighbor of $u$, for $\ell\in[s]$.
    Since $T$ is Eulerian, we have $\mathbb P[X_\ell=1]=\frac{1}{2}$ for every $\ell\in[s]$.
    By linearity of expectation, $\mathbb E\left[d_{T_{\min\{i,j\},\max\{i,j\}}}^+(u)\right]=\sum_{\ell=1}^s\mathbb E[X_\ell]=\frac{s}{2}.$
    Since the vertices are sampled without replacement, the random variables $X_\ell$ are pairwise negatively correlated.
    Thus,
    \[\begin{aligned} \operatorname{Var}\left[d_{T_{\min\{i,j\},\max\{i,j\}}}^+(u)\right]=\sum_{\ell=1}^s\operatorname{Var}[X_\ell] +2\sum_{1\le a<b\le s} \operatorname{Cov}[X_a,X_b]\le \sum_{\ell=1}^s\operatorname{Var}[X_\ell]=\frac{s}{4}. \end{aligned}\]
    Hence, by the Cauchy--Schwarz inequality,
    \[\mathbb E\left[\left|d_{T_{\min\{i,j\},\max\{i,j\}}}^+(u)-\frac{s}{2}\right|\right]\le \sqrt{\operatorname{Var}\left[d_{T_{\min\{i,j\},\max\{i,j\}}}^+(u)\right]}\le \frac{\sqrt{s}}{2}.\]
    By the law of total expectation and linearity of expectation, we have
    \[\mathbb E\left[\sum_{\substack{i,j\in[r]\\i\ne j}}\sum_{u\in V_i} \left|d_{T_{\min\{i,j\},\max\{i,j\}}}^+(u)-\frac{s}{2}\right|\right]\le r^2s\cdot\frac{\sqrt{s}}{2}=o(n^2).\]
    Hence, there exists a partition satisfying $\sum_{\substack{i,j\in[r],i\ne j}}\sum_{u\in V_i} \left|d_{T_{\min\{i,j\},\max\{i,j\}}}^+(u)-\frac{s}{2}\right|=o(n^2).$
    Hence, there exists a $C_4$-packing of $T$ of size at least $\left(1-\frac{\varepsilon}{2}\right) \binom r2\frac{s^2}{4} -o\left(n^2\right) \ge (1-\varepsilon)\frac{n^2}{8}$ for sufficiently large $n$, since $rs=n-o(n)$.

\end{proof}

\section{Exact $C_4$-decompositions}

\subsection{The small part case}
\begin{proof}[Proof of Theorem~\ref{thm:main2} for $m\le 6$]
    Let $m\in\{2,4,6\}$ and let $n$ be a positive even integer.
    Let $D$ be an Eulerian orientation of $K_{m,n}$ with vertex classes $U$ and $V$.

    \medskip
    \noindent\textbf{Case 1. $m\in\{2,4\}$ and $n$ is a positive integer.}\quad
    Fix $v_0\in V$.
    Since $D$ is Eulerian, we have
    \begin{align}\label{inq:com-nei}
        \sum_{v\in V} |N_D^-(v)\cap N_D^-(v_0)|=\sum_{u\in N_D^-(v_0)}d_D^+(u)=\frac{mn}{4}.
    \end{align}
    If $N_D^-(v)\cap N_D^-(v_0)\ne\emptyset$ for every $v\in V$, then $\sum_{v\in V} |N_D^-(v)\cap N_D^-(v_0)|\ge n-1+\frac{m}{2}.$
    Since $m\in\{2, 4\}$, by \eqref{inq:com-nei}, there exists $v_1\in V$ such that $N_D^-(v_1)\cap N_D^-(v_0)=\emptyset$, which implies $N_D^-(v_1)=N_D^+(v_0)$ and $N_D^+(v_1)=N_D^-(v_0)$.
    For every $u\in N_D^-(v_0)$ and $w\in N_D^+(v_0)$, the arcs $uv_0,v_0w,wv_1,v_1u$ form a copy of $C_4$.
    Pairing the vertices in $N_D^-(v_0)$ bijectively with those in $N_D^+(v_0)$ thus yields $\frac{m}{2}$ pairwise arc-disjoint copies of $C_4$ covering all arcs of $D[U\cup\{v_0,v_1\}]$.
    Repeatedly choosing and deleting such pairs $\{v_0,v_1\}$ yields a $C_4$-decomposition of $D$.

    \medskip
    \noindent\textbf{Case 2. $m=6$ and $n=6$.}\quad
    If there exist two vertices in $V$ with complementary in-neighborhoods, then the arcs incident with these two vertices can be decomposed as above, and the remaining Eulerian orientation of $K_{6,4}$ admits a $C_4$-decomposition.
    Thus, we may assume that no such pair exists.
    Fix $v_0\in V$ and write $N_D^-(v_0)=\{x_1,x_2,x_3\}$ and $N_D^+(v_0)=\{y_1,y_2,y_3\}$.
    By \eqref{inq:com-nei}, $\sum_{v\in V\setminus\{v_0\}} |N_D^-(v)\cap N_D^-(v_0)|=6.$
    Since each summand is positive, exactly one vertex $v_1\in V\setminus\{v_0\}$ has two common in-neighbors with $v_0$, while each of the remaining four vertices has exactly one.
    By relabeling, we may assume that $N_D^-(v_1)=\{x_1,x_2,y_3\}$.
    Applying the same argument to $v_1$, we see that $v_0$ is the unique vertex in $V\setminus\{v_1\}$ having two common in-neighbors with $v_1$.
    Hence, for every $v\in V\setminus\{v_0,v_1\}$, $|N_D^-(v)\cap N_D^-(v_0)|=|N_D^-(v)\cap N_D^-(v_1)|=1.$
    Consequently, since $D$ is Eulerian, $\{N_D^-(v):v\in V\setminus\{v_0,v_1\}\}=\big\{\{x_1,y_1,y_2\},\{x_2,y_1,y_2\}, \{x_3,y_2,y_3\},\{x_3,y_1,y_3\}\big\}.$
    By relabeling, we may assume that $v_2,v_3,v_4,v_5 \in V\setminus\{v_0,v_1\}$ such that $N_D^-(v_2)=\{x_1,y_1,y_2\}, N_D^-(v_3)=\{x_2,y_1,y_2\}, N_D^-(v_4)=\{x_3,y_2,y_3\}, N_D^-(v_5)=\{x_3,y_1,y_3\}.$
    Hence, the arc set of $D$ is completely determined up to relabeling.
    Then $\big\{(x_1,v_2,x_3,v_4),\allowbreak (y_1,v_2,y_3,v_4),\allowbreak (x_1,v_0,y_1,v_3),\allowbreak (x_2,v_3,x_3,v_5),\allowbreak (y_2,v_3,y_3,v_5),\allowbreak (x_2,v_0,y_2,v_2),\allowbreak (x_1,v_1,y_1,v_5),\allowbreak (x_2,v_1,y_2,v_4),\allowbreak (x_3,v_0,y_3,v_1)\big\}$, forms a $C_4$-decomposition of $D$.

    \medskip
    \noindent\textbf{Case 3. $m=6$ and $n>6$ is a positive integer.}\quad
    It suffices to show that there exists a nonempty subset $V'\subseteq V$ with $|V'|\le 6$ such that $D[U\cup V']$ is Eulerian.
    Indeed, deleting $V'$ leaves an Eulerian bipartite tournament.
    Repeating this procedure until at most 6 vertices remain in $V$ and applying Case~1 and Case~2 to each deleted part and the remaining part yields a $C_4$-decomposition of $D$.

    Fix $v_0\in V$.
    If $N_D^-(v)\cap N_D^-(v_0)=\emptyset$ for some $v\in V$, then we can take $V'=\{v_0,v\}$.
    Thus, we may assume that $N_D^-(v)\cap N_D^-(v_0)\ne\emptyset$ for every $v\in V$.
    Write $N_D^-(v_0)=\{x_1,x_2,x_3\}$ and $N_D^+(v_0)=\{y_1,y_2,y_3\}$.
    Let $W:=\{v\in V: |N_D^-(v)\cap N_D^-(v_0)|=1\}.$
    By \eqref{inq:com-nei}, we have $\frac{3n}{2}\ge |W|+2(n-|W|)+1,$ and hence $|W|>\frac{n}{2}$.
    Since $|W|>\frac{n}{2}$ and $|N_D^+(x_i)|=|N_D^-(y_i)|=\frac{n}{2}$ for each $i\in[3]$, we have $N_D^+(x_i)\cap W\ne\emptyset$ and $N_D^-(y_i)\cap W\ne\emptyset$.
    By the definition of $W$, each $v\in W$ has exactly one in-neighbor and two out-neighbors in $\{x_1,x_2,x_3\}$, and two in-neighbors and one out-neighbor in $\{y_1,y_2,y_3\}$.
    Hence, for each $i\in[3]$, we can choose a directed path $x_{i}v_iy_{j_i}$ with $v_i\in W$ so that $|\{j_1,j_2,j_3\}|$ is maximum.
    By the definition of $W$, each vertex in $W$ lies on exactly one directed path of length two from $N_D^-(v_0)$ to $N_D^+(v_0)$, and hence, $v_1,v_2,v_3$ are pairwise distinct.

    If $j_1,j_2,j_3$ are pairwise distinct, then every vertex in $U$ has exactly two in-neighbors and two out-neighbors in $\{v_0,v_1,v_2,v_3\}$.
    Thus, we can take $V'=\{v_0,v_1,v_2,v_3\}$.
    Suppose that by relabeling, $j_1=j_2=j_3=1$.
    Since $N_D^-(y_2)\cap W\ne \emptyset$, there exists a directed path $x_i v y_2$ for some $i\in[3]$ and $v\in W$.
    Replacing $x_i v_i y_{1}$ with $x_i v y_2$ increases the number of distinct endpoints from one to two, contradicting maximality.
    Hence by relabeling, we may assume that $j_1=j_2=3$ and $j_3=1$.
    Since $N_D^-(y_2)\cap W\ne \emptyset$, there exists a directed path $x_{i_0}v_4y_2$ with $v_4\in W$ for some $i_0\in [3]$.
    If $i_0\in[2]$, then replacing $x_{i_0}v_{i_0}y_3$ with $x_{i_0}v_4y_2$ increases the number of distinct endpoints from two to three, contradicting maximality.
    Thus, $i_0=3$.
    Similarly, there is no directed path $x_i v y_1$ with $i\in[2]$ and $v\in W$, since otherwise replacing $x_iv_iy_3$ with $x_i v y_1$ and $x_3v_3y_1$ with $x_3v_4y_2$ also contradicts maximality.
    Consequently, there is no directed path $x_i v y_j$ with $i,j\in[2]$ and $v\in W$.
    By the definition of $W$, the vertices $v_1,v_2,v_3,v_4$ are pairwise distinct.
    Since $D$ is Eulerian and $x_3v_0,v_0y_3\in E(D)$, there exists $v_5\in V$ such that $v_5\ne v_0$ and $y_3v_5,v_5x_3\in E(D)$.
    If $v_5\in W$, then there exists a directed path $x_iv_5y_j$ for some $i,j\in[2]$, a contradiction.
    Thus, $v_5\notin W$.
    Since $|N_D^-(v_5)\cap N_D^-(v_0)|>1$, we have $N_D^-(v_5)=\{x_1,x_2,y_3\}$.
    Let $V':=\{v_0,v_1,v_2,v_3,v_4,v_5\}$.
    By construction, every vertex in $U$ has exactly three in-neighbors and three out-neighbors in $V'$.
    Thus, $D[U\cup V']$ is Eulerian, as desired.
\end{proof}
\subsection{The highly unbalanced case}
Our proof of the highly unbalanced case proceeds by partitioning the arcs of $D$ into directed paths of length two with both endpoints in the smaller vertex class.
The key is to ensure that, for every pair of endpoints, the numbers of paths in the two opposite directions are equal.
To achieve this, we first reserve sufficiently many vertices for subsequent switches and then use linear programming to obtain an initial partition with bounded imbalances.
Finally, we eliminate these imbalances in two steps by performing suitable local switches, thereby obtaining a $C_4$-decomposition of $D$.
\begin{proof}[Proof of Theorem \ref{thm:main2} for $n\ge 2m^7$]
    Let $m,n$ be positive even integers with $n\ge 2m^7$.
    Let $D$ be an Eulerian orientation of $K_{m,n}$ with vertex classes $U=\{u_1,\dots,u_m\}$ and $V=\{v_1,\dots,v_n\}$.
    For distinct $i,j\in[m]$ with $i<j$, let $A_{ij}:=N_D^+(u_i)\cap N_D^-(u_j),$ and $B_{ij}:=N_D^-(u_i)\cap N_D^+(u_j).$
    Since $D$ is Eulerian, $|A_{ij}|=|B_{ij}|$.
    For each $v\in V$, let $K_{N_D^-(v),N_D^+(v)}$ denote the complete bipartite graph with vertex classes $N_D^-(v)$ and $N_D^+(v)$, and let $\mathcal M_v$ be the collection of all perfect matchings of $K_{N_D^-(v),N_D^+(v)}$.
    For each $v\in V$, fix a choice of $M_v\in \mathcal M_v$.
    For distinct $i,j\in[m]$ with $i<j$, let $a_{ij}:=|\{v\in A_{ij}:u_iu_j\in M_v\}|,$ and $b_{ij}:=|\{v\in B_{ij}:u_iu_j\in M_v\}|.$
    Let $c_{ij}:=a_{ij}-b_{ij}$.
    We claim that if there exists a family of perfect matchings $\{M_v\in \mathcal M_v:v\in V\}$ such that $c_{ij}=0$ for every distinct $i,j\in [m]$ with $i<j$, then there exists a $C_4$-decomposition of $D$.
    Actually, the chosen perfect matchings partition the arcs of $D$ into directed paths of length two with both endpoints in $U$, that is, $E(D)=\bigsqcup_{v\in V} \bigsqcup_{\substack{u_i\in N_D^-(v),\, u_j\in N_D^+(v)\\u_iu_j\in M_v}} \{u_iv,vu_j\}$, where $\sqcup$ denotes the disjoint union.
    For each pair $i,j\in[m]$ with $i<j$, if $a_{ij}=b_{ij}$, then the paths from $u_i$ to $u_j$ can be paired with those from $u_j$ to $u_i$ to form copies of $C_4$.
    Thus, it suffices to choose $M_v\in\mathcal M_v$ for each $v\in V$ so that $c_{ij}=0$ for all distinct $i,j\in[m]$ with $i<j$.
    Fix $i\in[m]$.
    Since $D$ is Eulerian, we have
    \begin{align}\label{inq:sum_c_ij}
        \sum_{\substack{j\in[m]\\j>i}}c_{ij} -\sum_{\substack{j\in[m]\\j<i}}c_{ji}=\sum_{\substack{j\in[m]\\j>i}}(a_{ij}-b_{ij}) +\sum_{\substack{j\in[m]\\j<i}}(b_{ji}-a_{ji})=d_D^+(u_i)-d_D^-(u_i)=0.
    \end{align}
    Thus, $\sum_{\substack{j\in[m],j>i}}c_{ij}=\sum_{\substack{j\in[m],j<i}}c_{ji}.$
    If $m=2$, then $c_{12}=0$ for any choice of the matchings.
    Hence, we assume $m\ge4$.

    \medskip
    \noindent\textbf{Step 1. Reserving vertices for switches.}\quad
    We first show that, after relabeling the vertices in $U$ if necessary, there exists a partition of $[m]$ into two sets $X=\left[\frac{m}{2}\right]$ and $Y=[m]\setminus X$, and two indices $x\in X$ and $y\in Y$ such that for each $i\in X\setminus\{x\}$ and $j\in Y\setminus\{y\}$, we can choose two sets $V_{ij}^{(1)},V_{ij}^{(2)}\subseteq A_{xy}\cap A_{ij}$ of size $\frac{m^5}{4}$, with the sets in $\left\{V_{ij}^{(s)}: i\in X\setminus\{x\}, j\in Y\setminus\{y\},s\in[2]\right\}$ pairwise disjoint.

    We first choose $x$ and $y$.
    By double counting the triples $(v,i,j)$ with $v\in V$, $1\le i<j\le m$ and $v\in A_{ij}\cup B_{ij}$, we have $2\sum_{\substack{i,j\in[m], i<j}}|A_{ij}|=\sum_{i,j\in[m],i<j}(|A_{ij}|+|B_{ij}|)=\sum_{v\in V}d_D^-(v)d_D^+(v)=\frac{nm^2}{4}.$
    Consequently, there exist $1\le x<y\le m$ such that $|A_{xy}| \ge\frac{nm^2}{8\binom{m}{2}}=\frac{nm}{4(m-1)} \ge\frac{n}{4}.$
    We next choose the partition of $[m]$.
    For each $v\in A_{xy}$, let $X_v:=\{i\in[m]:u_i\in N_D^-(v)\}$ and $Y_v:=\{j\in[m]:u_j\in N_D^+(v)\}.$
    Then $X_v,Y_v$ form a partition of $[m]$ with $|X_v|=|Y_v|=\frac{m}{2}$, $x\in X_v$ and $y\in Y_v$.
    For each $v\in A_{xy}$, let $S(v):=\sum_{\substack{i\in X_v\setminus\{x\}\\j\in Y_v\setminus\{y\}}} \frac{1}{|A_{xy}\cap N_D^+(u_i)\cap N_D^-(u_j)|}.$
    Note that
    \[\begin{aligned} \sum_{v\in A_{xy}}S(v)=\sum_{\substack{i,j\in[m]\\i\ne x,\ j\ne y,\ i\ne j}} \sum_{\substack{v\in A_{xy}\\i\in X_v, j\in Y_v}} \frac{1}{|A_{xy}\cap N_D^+(u_i)\cap N_D^-(u_j)|} \le \sum_{\substack{i,j\in[m]\\i\ne x,\ j\ne y,\ i\ne j}}1 \le m^2, \end{aligned}\]
    where each inner sum equals one if the corresponding intersection is nonempty and zero otherwise.
    Consequently, $\frac{1}{|A_{xy}|}\sum_{v\in A_{xy}}S(v) \le \frac{m^2}{|A_{xy}|} \le \frac{4m^2}{n} \le \frac{2}{m^5}.$
    Then there exists \(v_0\in A_{xy}\) such that $S(v_0)\le\frac{2}{m^5}.$
    Set $X:=X_{v_0}$ and $Y:=Y_{v_0}$.
    By relabeling the vertices of $U$, we may assume that $X=\left[\frac{m}{2}\right]$ and $Y=[m]\setminus X$, retaining the notation $x,y$ for the corresponding indices.
    Then $\sum_{\substack{i\in X\setminus\{x\}, j\in Y\setminus\{y\}}} \frac{1}{|A_{xy}\cap A_{ij}|}=S(v_0) \le \frac{2}{m^5}.$
    We now choose pairwise disjoint sets $V_{ij}^{(1)},V_{ij}^{(2)}\subseteq A_{xy}\cap A_{ij}$ with $\left|V_{ij}^{(1)}\right|=\left|V_{ij}^{(2)}\right|=\frac{m^5}{4}$ for all $i\in X\setminus\{x\}$ and $j\in Y\setminus\{y\}$.
    Order the pairs in $(X\setminus\{x\})\times(Y\setminus\{y\})$ as $(i_1,j_1),\ldots,\left(i_{\left(\frac{m}{2}-1\right)^2},j_{\left(\frac{m}{2}-1\right)^2}\right)$ such that the sizes of the corresponding intersections $A_{xy}\cap A_{i_kj_k}$ are nondecreasing for $k\in\left[\left(\frac{m}{2}-1\right)^2\right]$.
    For each $k\in \left[\left(\frac{m}{2}-1\right)^2\right]$, we have $\frac{k}{|A_{xy}\cap A_{i_kj_k}|} \le \sum_{\ell=1}^{k} \frac{1}{|A_{xy}\cap A_{i_\ell j_\ell}|} \le \frac{2}{m^5},$ which implies that $|A_{xy}\cap A_{i_kj_k}| \ge \frac{km^5}{2}.$
    We greedily choose $V_{i_kj_k}^{(1)}$ and $V_{i_kj_k}^{(2)}$ in this order.
    At the $k$-th step, at most $\frac{(k-1)m^5}{2}$ vertices have been chosen.
    Thus, at least $\frac{km^5}{2}-\frac{(k-1)m^5}{2}=\frac{m^5}{2}$ vertices in $A_{xy}\cap A_{i_kj_k}$ remain available, from which we can choose two disjoint sets $V_{i_kj_k}^{(1)}$ and $V_{i_kj_k}^{(2)}$, each of size $\frac{m^5}{4}$.
    This completes the construction.

    \medskip
    \noindent\textbf{Step 2. Choosing the initial perfect matchings.}\quad
    For each $i\in X\setminus\{x\}$ and $j\in Y\setminus\{y\}$, let $P_{ij}^{(1)}:=\{u_iu_j,u_xu_y\}$ and $P_{ij}^{(2)}:=\{u_iu_y,u_xu_j\}.$
    We will choose a perfect matching $M_v\in\mathcal M_v$ for each $v\in V$ such that $|c_{ij}|\le m^2$ for every $i\ne j$ with $i<j$ and $\sum_{i,j\in[m],i<j}|c_{ij}|\le m^3.$
    Moreover, for each $i\in X\setminus\{x\}$, $j\in Y\setminus\{y\}$ and $s\in[2]$, we will ensure that $\left|\left\{v\in V_{ij}^{(s)}:P_{ij}^{(s)}\subseteq M_v\right\}\right| \ge \frac{m^4}{2}-m^2.$

    Fix $v\in V$.
    If $v\in V_{ij}^{(s)}$ for some $i\in X\setminus\{x\}$, $j\in Y\setminus\{y\}$ and $s\in[2]$, then the two edges in $P_{ij}^{(s)}$ form a matching in $K_{N_D^-(v),N_D^+(v)}$.
    The sets $V_{ij}^{(s)}$ are pairwise disjoint, so at most one such pair of edges is prescribed at $v$.
    Match the remaining $\frac{m}{2}-2$ vertices in $N_D^-(v)$ bijectively with the remaining $\frac{m}{2}-2$ vertices in $N_D^+(v)$ to obtain a perfect matching $M_{v,1}$ containing $P_{ij}^{(s)}$.
    If $v$ belongs to none of the sets $V_{ij}^{(s)}$, choose an arbitrary $M_{v,1}\in\mathcal M_v$.
    Write $N_D^-(v)=\left\{w_1,\dots,w_{\frac{m}{2}}\right\}$ and $N_D^+(v)=\left\{w'_1,\dots,w'_{\frac{m}{2}}\right\}$ so that $M_{v,1}=\left\{w_kw'_k:k\in\left[\frac{m}{2}\right]\right\}$.
    For each $\ell\in\left[\frac{m}{2}\right]$, let $M_{v,\ell}:=\left\{w_kw'_{k+\ell-1}:k\in\left[\frac{m}{2}\right]\right\},$ where the subscripts of $w'_k$ are taken modulo $\frac{m}{2}$.
    For each fixed $\ell$, the partners of $w_1,\dots,w_{\frac{m}{2}}$ are distinct, and hence $M_{v,\ell}$ is a perfect matching.
    For each fixed $k$, as $\ell$ ranges over $\left[\frac{m}{2}\right]$, the vertex $w_k$ is matched with each vertex in $N_D^+(v)$ exactly once.
    Thus, $M_{v,1},\dots,M_{v,\frac{m}{2}}$ partition the edge set of $K_{N_D^-(v),N_D^+(v)}$.
    We do this for every $v\in V$.

    For distinct $i,j\in[m]$ with $i<j$, $v\in V$ and $\ell\in\left[\frac{m}{2}\right]$, let $\varepsilon_{ij}(v,\ell)$ be $1$ if $v\in A_{ij}$ and $u_iu_j\in M_{v,\ell}$, $-1$ if $v\in B_{ij}$ and $u_iu_j\in M_{v,\ell}$, and $0$ otherwise.
    For every $v\in V$ and $\ell\in\left[\frac{m}{2}\right]$, let $\lambda_{v,\ell}$ denote the nonnegative weight assigned to $M_{v,\ell}$.
    We require that
    \begin{itemize}
        \item[$(1)$] for every $v\in V$, $\sum_{\ell=1}^{\frac{m}{2}}\lambda_{v,\ell}=1;$
        \item[$(2)$] for every $i,j\in[m]$ with $i<j$, $\sum_{v\in V}\sum_{\ell=1}^{\frac{m}{2}} \lambda_{v,\ell}\varepsilon_{ij}(v,\ell)=0;$
        \item[$(3)$] for every $i\in X\setminus\{x\}$, $j\in Y\setminus\{y\}$ and $s\in[2]$, $\sum_{v\in V_{ij}^{(s)}}\lambda_{v,1}=\frac{m^4}{2}.$
    \end{itemize}
    To see that such weights exist, let $\lambda_{v,\ell}=\frac{2}{m}$ for every $v\in V$ and $\ell\in\left[\frac{m}{2}\right]$.
    Then $(1)$ clearly holds.
    Fix $i,j\in[m]$ with $i<j$.
    For each $v\in A_{ij}\cup B_{ij}$, exactly one of $M_{v,1},\dots,M_{v,\frac{m}{2}}$ contains $u_iu_j$.
    Thus, $\sum_{v\in V}\sum_{\ell=1}^{\frac{m}{2}} \lambda_{v,\ell}\varepsilon_{ij}(v,\ell)=\frac{2}{m}(|A_{ij}|-|B_{ij}|)=0$.
    Hence, $(2)$ follows.
    Moreover, for every $i\in X\setminus\{x\}$, $j\in Y\setminus\{y\}$ and $s\in[2]$, $\sum_{v\in V_{ij}^{(s)}}\lambda_{v,1}=\frac{2}{m}\left|V_{ij}^{(s)}\right|=\frac{2}{m}\cdot\frac{m^5}{4}=\frac{m^4}{2}$.
    Hence, $(3)$ follows.
    Since (1)--(3) consist of $n+\binom{m}{2}+2\left(\frac{m}{2}-1\right)^2 \le n+m^2$ equations, by linear dependence, we can successively reduce the number of positive weights while maintaining a nonnegative solution to (1)--(3) until at most $n+m^2$ weights are positive.
    For each $v\in V$, choose $\ell_v\in\left[\frac{m}{2}\right]$ with $\lambda_{v,\ell_v}>0$ and let $M_v:=M_{v,\ell_v}$.

    We now verify that the chosen perfect matchings satisfy the required conditions.
    Let $V^*$ be the set of vertices $v\in V$ for which at least two of $\lambda_{v,1},\dots,\lambda_{v,\frac{m}{2}}$ are positive.
    By $(1)$, each vertex in $V$ has at least one positive weight.
    Thus, $n-|V^*|+2|V^*|\le n+m^2$, and hence $|V^*|\le m^2$.
    For $v\notin V^*$, we have $\lambda_{v,\ell_v}=1$ and $\lambda_{v,\ell}=0$ for all $\ell\ne\ell_v$.
    Hence, by (2), we have
    \begin{align*}
        c_{ij}=\sum_{v\in V}\varepsilon_{ij}(v,\ell_v)=\sum_{v\in V}\left(\varepsilon_{ij}(v,\ell_v) -\sum_{\ell=1}^{\frac{m}{2}} \lambda_{v,\ell}\varepsilon_{ij}(v,\ell)\right)=\sum_{v\in V^*}\left(\varepsilon_{ij}(v,\ell_v) -\sum_{\ell=1}^{\frac{m}{2}} \lambda_{v,\ell}\varepsilon_{ij}(v,\ell)\right).
    \end{align*}
    Since $A_{ij}\cap B_{ij}=\emptyset$, for each fixed $v\in V$, we have either $\varepsilon_{ij}(v,\ell)\in\{0,1\}$ for all $\ell\in\left[\frac{m}{2}\right]$ or $\varepsilon_{ij}(v,\ell)\in\{0,-1\}$ for all $\ell\in\left[\frac{m}{2}\right]$.
    Thus, $|c_{ij}| \le\sum_{v\in V^*}\left|\varepsilon_{ij}(v,\ell_v) -\sum_{\ell=1}^{\frac{m}{2}} \lambda_{v,\ell}\varepsilon_{ij}(v,\ell)\right| \le |V^*|\le m^2.$
    Moreover, for each fixed $v\in V$ and $\ell\in\left[\frac{m}{2}\right]$, since each perfect matching $M_{v,\ell}$ consists of $\frac{m}{2}$ edges, we have $\sum_{i,j\in [m],i<j} |\varepsilon_{ij}(v,\ell)|=\frac{m}{2}.$
    Consequently,
    \begin{align*}
        \sum_{\substack{i,j\in[m]\\i<j}}|c_{ij}| \le\sum_{v\in V^*}\sum_{\substack{i,j\in[m]\\i<j}} \left(|\varepsilon_{ij}(v,\ell_v)| +\sum_{\ell=1}^{\frac{m}{2}} \lambda_{v,\ell}|\varepsilon_{ij}(v,\ell)|\right)=\sum_{v\in V^*} \left(\frac{m}{2} +\sum_{\ell=1}^{\frac{m}{2}}\lambda_{v,\ell} \frac{m}{2}\right)=m|V^*|,
    \end{align*}
    which is at most $m^3$.
    Finally, fix $i\in X\setminus\{x\}$, $j\in Y\setminus\{y\}$ and $s\in[2]$.
    For every $v\in V_{ij}^{(s)}\setminus V^*$, if $\lambda_{v,1}=1$, then $M_v=M_{v,1}$ contains $P_{ij}^{(s)}$.
    Thus, by (3), we have
    \begin{align*}
        \left|\left\{v\in V_{ij}^{(s)}: P_{ij}^{(s)}\subseteq M_v\right\}\right| \ge\sum_{v\in V_{ij}^{(s)}\setminus V^*} \lambda_{v,1}\ge\frac{m^4}{2}-|V^*|\ge\frac{m^4}{2}-m^2.
    \end{align*}

    \medskip
    \noindent\textbf{Step 3. Eliminating internal imbalances.}\quad
    We now modify the perfect matchings so that $c_{ij}$ becomes zero for each $\{i,j\}\in \binom{X}{2}\cup \binom{Y}{2}$ with $i<j$.
    We call an edge $u_iu_j$ of $M_v$ \emph{internal to $X$} if $i,j\in X$, and \emph{internal to $Y$} if $i,j\in Y$.
    We call it a \emph{crossing edge} if one of $i,j$ belongs to $X$ and the other belongs to $Y$.
    Suppose that $M_v$ contains $h$ edges internal to $X$.
    Then exactly $\frac{m}{2}-2h$ vertices with indices in $X$ are incident with crossing edges.
    These edges cover exactly $\frac{m}{2}-2h$ vertices with indices in $Y$.
    The remaining $2h$ vertices with indices in $Y$ form $h$ edges of $M_v$ internal to $Y$.
    Therefore, we can pair the edges of $M_v$ internal to $X$ bijectively with those internal to $Y$.
    Let $H$ be the bipartite multigraph with vertex classes $\binom{X}{2}$ and $\binom{Y}{2}$, obtained by adding an edge labeled $v$ between $\{i,j\}$ and $\{i',j'\}$ whenever $u_iu_j$ and $u_{i'}u_{j'}$ are paired in $M_v$, for each $v\in V$.

    We next define a collection of edge-disjoint trails on $H$.
    For each $\{i,j\}\in V(H)$ with $i<j$ and edge $e_v\ni\{i,j\}$ with label $v$ in $H$, let $\sigma(ij,e_v)$ be $1$ if $v\in A_{ij}$ and $-1$ if $v\in B_{ij}$.
    Then for each $\{i,j\}\in V(H)$ with $i<j$, $c_{ij}=\sum_{e_v\ni \{i,j\}}\sigma(ij,e_v)$.
    For each $\{i,j\}\in V(H)$ with $i<j$, choose $\min\{a_{ij},b_{ij}\}$ disjoint pairs of its incident edges $(e_v,e_w)$ such that $\sigma(ij,e_v)=1$ and $\sigma(ij,e_w)=-1$.
    Consequently, exactly $|c_{ij}|$ incident edges remain unpaired at $\{i,j\}$.
    Starting from an edge $e_v$ that is unpaired at one of its endpoints, we traverse $e_v$ from this endpoint and, at its other endpoint, continue along the edge paired with $e_v$, if such an edge exists.
    We repeat this procedure until reaching an endpoint at which the current edge is unpaired.
    Since no edge of the resulting trail is paired with an edge outside the trail, repeating this procedure until all unpaired edges at every vertex are covered yields a collection $\mathcal T$ of edge-disjoint trails.
    Note that $|\mathcal T|=\frac{1}{2} \sum_{\substack{\{i,j\}\in V(H),i<j}} |c_{ij}| \le \frac{m^3}{2}.$
    We next shorten each trail in $\mathcal T$.
    Suppose that a subtrail $(e_{v_a},\ldots,e_{v_b})$ starts and ends at the same vertex $\{i,j\}$ with $i<j$, and satisfies $\sigma(ij,e_{v_a})+\sigma(ij,e_{v_b})=0.$
    Since consecutive edges have opposite signs at their common vertex, the signs of this subtrail cancel at every vertex.
    We therefore delete this subtrail and repeat the procedure until no such subtrail remains.
    After shortening, a trail cannot arrive at the same vertex twice with the same sign, since otherwise the intervening subtrail could be deleted.
    Similarly, it cannot leave the same vertex twice with the same sign.
    Consequently, for every $T\in\mathcal T$, every $\{i,j\}\in V(H)$ with $i<j$ and every $s\in\{-1,1\}$,
    \begin{align}\label{inq:e_v}
        \left|\left\{e_v\in E(T): e_v\ni\{i,j\},\ \sigma(ij,e_v)=s\right\}\right| \le 2.
    \end{align}

    For each edge $e_v=\{\{i,j\},\{i',j'\}\}\in E(H)$ with $i<j$ and $i'<j'$, we can replace the two corresponding internal edges in $M_v$ by two crossing edges while keeping $M_v$ a perfect matching.
    More precisely, we replace $u_iu_j$ and $u_{i'}u_{j'}$ by $u_iu_{j'}$ and $u_ju_{i'}$ if $\sigma(ij,e_v)=\sigma(i'j',e_v)$, and by $u_iu_{i'}$ and $u_ju_{j'}$ otherwise.
    We call this operation a \emph{switch} associated with $e_v$.
    Such a switch decreases $c_{ij}$ and $c_{i'j'}$ by $\sigma(ij,e_v)$ and $\sigma(i'j',e_v)$, respectively.
    Let $J:=\bigcup_{T\in\mathcal T}E(T)$.
    Since every edge outside the original trails is paired at both endpoints with edges outside these trails, and the signs of each deleted subtrail cancel at every vertex, we have for every $\{i,j\}\in V(H)$ with $i<j$, $\sum_{\substack{e_v\in E(H)\setminus J, e_v\ni\{i,j\}}} \sigma(ij,e_v)=0,$ and hence, $\sum_{\substack{e_v\in J, e_v\ni\{i,j\}}} \sigma(ij,e_v)=c_{ij}.$
    Performing the switches associated with all edges in $J$ therefore reduces $c_{ij}$ to zero for every $\{i,j\}\in V(H)$ with $i<j$.
    By construction, distinct switches in the same $M_v$ involve disjoint sets of vertices and hence can be performed independently.
    Moreover, since these switches do not remove any crossing edge and both edges in $P_{ij}^{(s)}$ are crossing edges, we still have $\left|\left\{v\in V_{ij}^{(s)}: P_{ij}^{(s)}\subseteq M_v\right\}\right| \ge \frac{m^4}{2}-m^2$ for every $i\in X\setminus\{x\}$, $j\in Y\setminus\{y\}$ and $s\in[2]$.

    \medskip
    \noindent\textbf{Step 4. Eliminating crossing imbalances.}\quad
    We next modify the perfect matchings so that $c_{ij}$ becomes zero for each $i\in X$ and $j\in Y$.
    Fix $i\in X$ and $j\in Y$.
    A switch associated with $e_v$ increasing $c_{ij}$ must create the edge $u_iu_j$ in $M_v$ with $v\in A_{ij}$ and remove an internal edge $u_iu_z$ for some $z\in X\setminus\{i\}$ in $M_v$.
    Since $v\in A_{ij}$ and $u_iu_z\in M_v$, we have $u_i\in N_D^-(v)$ and $u_z\in N_D^+(v)$.
    Thus, $\sigma(iz,e_v)=1,$ if $i<z,$ and $\sigma(zi,e_v)=-1,$ if $z<i.$
    Hence, for each fixed $z\in X\setminus\{i\}$, the edges incident with $\{i,z\}$ whose associated switches increase $c_{ij}$ must have the same sign at $\{i,z\}$.
    By \eqref{inq:e_v}, each trail contains at most two such edges for each $z$, and hence at most $2|X\setminus\{i\}|=m-2$ edges whose associated switches increase $c_{ij}$.
    Similarly, each trail contains at most $m-2$ edges whose associated switches decrease $c_{ij}$.
    It follows that the absolute net change in $c_{ij}$ due to the switches associated with each trail is at most $m-2$.
    After performing all switches, we therefore have $|c_{ij}| \le m^2+(m-2)|\mathcal T| \le m^2+(m-2)\frac{m^3}{2} \le \frac{m^4}{2}-m^2.$

    Fix $i\in X\setminus\{x\}$ and $j\in Y\setminus\{y\}$.
    If $c_{ij}>0$, we choose $c_{ij}$ vertices $v\in V_{ij}^{(1)}$ with $P_{ij}^{(1)}\subseteq M_v$ and replace $P_{ij}^{(1)}$ by $P_{ij}^{(2)}$ in each corresponding $M_v$.
    If $c_{ij}<0$, we choose $-c_{ij}$ vertices $v\in V_{ij}^{(2)}$ with $P_{ij}^{(2)}\subseteq M_v$ and perform the reverse switches.
    This can be done since $\left|\left\{v\in V_{ij}^{(s)}:P_{ij}^{(s)}\subseteq M_v\right\}\right| \ge \frac{m^4}{2}-m^2$ for $s\in\{1,2\}$ and $|c_{ij}|\le\frac{m^4}{2}-m^2$.
    Since replacing $P_{ij}^{(1)}$ by $P_{ij}^{(2)}$ in $M_v$ decreases both $c_{ij}$ and $c_{xy}$ by one and increases both $c_{iy}$ and $c_{xj}$ by one, while the reverse switch has the opposite effect, in either case, we obtain $c_{ij}=0$.
    Since the sets in $\left\{V_{ij}^{(s)}: i\in X\setminus\{x\}, j\in Y\setminus\{y\},s\in[2]\right\}$ are pairwise disjoint, we can repeat this procedure for all $i\in X\setminus\{x\}$ and $j\in Y\setminus\{y\}$.
    Thus, $c_{ij}=0$ for every $i\in X\setminus\{x\}$ and $j\in Y\setminus\{y\}$.
    By \eqref{inq:sum_c_ij}, $\sum_{j\in Y}c_{ij}=0$ for every $i\in X,$ and $\sum_{i\in X}c_{ij}=0$ for every $j\in Y.$
    For each $i\in X\setminus\{x\}$, $0=\sum_{j\in Y}c_{ij}=\sum_{j\in Y\setminus\{y\}}c_{ij}+c_{iy}=c_{iy}.$
    Similarly, for each $j\in Y\setminus\{y\}$, $0=\sum_{i\in X}c_{ij}=\sum_{i\in X\setminus\{x\}}c_{ij}+c_{xj}=c_{xj}.$
    Finally, $0=\sum_{j\in Y}c_{xj}=\sum_{j\in Y\setminus\{y\}}c_{xj}+c_{xy}=c_{xy}.$
    Therefore, $c_{ij}=0$ for every $i,j\in[m]$ with $i<j$, as desired.
\end{proof}
\section{Conclusion}\label{Sec:Conclusion}
In this paper, we establish the asymptotic version of the Brualdi--Shen conjecture and, as a consequence, obtain asymptotically optimal $C_4$-packings in Eulerian tournaments.
We also resolve the conjecture in the small part and highly unbalanced cases, namely, for Eulerian orientations of $K_{m,n}$ with $m\le 6$ or $n\ge 2m^7$.
Despite these results, the Brualdi--Shen conjecture remains open in general.
A natural direction for further research is to extend the range of parameters for which exact $C_4$-decompositions exist, with the ultimate goal of resolving the conjecture for all positive even integers $m$ and $n$.
Another direction is to obtain explicit quantitative bounds on the number of uncovered arcs in both Eulerian bipartite tournaments and Eulerian tournaments.
\section*{Acknowledgments}
The authors would like to thank Jie Han for bringing this problem to their attention and providing helpful ideas.

\bigskip
\noindent\textbf{Declaration of the use of generative AI.}
Generative AI (ChatGPT) was used to assist with language editing and the exploration of ideas.
The authors reviewed and revised the AI-assisted content and take responsibility for the manuscript and its results.
\bibliographystyle{plain}
\bibliography{ref}

\end{document}